\documentclass[11pt,a4paper,reqno]{amsart}
\usepackage[T1]{fontenc}
\usepackage{lmodern,amsmath,amssymb,amsthm,mathtools}
\usepackage[margin=25mm,top=26mm,bottom=27mm,headheight=14pt]{geometry}
\usepackage{array,booktabs,microtype,enumitem}
\usepackage[svgnames]{xcolor}
\usepackage[colorlinks=true,linkcolor=MidnightBlue,citecolor=MidnightBlue,urlcolor=DarkSlateBlue]{hyperref}
\hypersetup{pdfauthor={Lingen Ding, Yihao Ding, Yongzhi Luan, Lin Wei},pdftitle={Dirac series of the split real group E8(8)},pdfsubject={Computer-assisted classification}}
\newtheorem{theorem}{Theorem}[section]
\newtheorem{proposition}[theorem]{Proposition}
\newtheorem{lemma}[theorem]{Lemma}
\newtheorem{computation}[theorem]{Finite computation}
\newtheorem*{mainresult}{Classification theorem}
\theoremstyle{definition}
\newtheorem*{example}{Example}
\numberwithin{equation}{section}
\newcommand{\g}{\mathfrak g}
\newcommand{\fk}{\mathfrak k}
\newcommand{\p}{\mathfrak p}
\newcommand{\ft}{\mathfrak t}
\newcommand{\fl}{\mathfrak l}
\newcommand{\fu}{\mathfrak u}
\newcommand{\fq}{\mathfrak q}
\newcommand{\C}{\mathbb C}
\newcommand{\Z}{\mathbb Z}
\newcommand{\HD}{H_D}
\newcommand{\DI}{\operatorname{DI}}
\newcommand{\Spin}{\operatorname{Spin}}
\newcommand{\supp}{\operatorname{supp}}
\newcommand{\dom}{\operatorname{dom}}
\newcommand{\atlas}{\texttt{atlas}}
\newcommand{\norm}[1]{\lVert #1\rVert}
\newcommand{\pair}[2]{\langle #1,#2\rangle}
\newcommand{\La}{\Lambda}
\newcommand{\thx}{\theta_x}
\newcommand{\HH}{\mathcal H}
\newcommand{\mM}{\mathcal M}
\newcommand{\mN}{\mathcal N}
\newcommand{\wm}{W^1}
\newcommand{\Gd}{\widehat G^{\,d}}
\setlist[enumerate]{itemsep=3pt,topsep=4pt,leftmargin=2em}

\begin{document}

\title[Dirac series of the split real group of type $E_8$]{Dirac series of the split real group $E_{8(8)}$}

\author[L. Ding]{Lingen Ding}
\address[L. Ding]{School of Mathematics, Foshan University, Foshan 528000, China}
\email{lingending@fosu.edu.cn}

\author[Y. Ding]{Yihao Ding}
\address[Y. Ding]{School of Mathematics, Suzhou University of Science and Technology, Suzhou 215009, China}
\email{dyhqxy0506@163.com}

\author[Y. Luan]{Yongzhi Luan}
\address[Y. Luan]{School of Mathematics, Shandong University, Jinan 250100, China}
\email{luanyongzhi@email.sdu.edu.cn}

\author[L. Wei]{Lin Wei}
\address[L. Wei]{School of Mathematical Sciences, Soochow University, Suzhou 215006, China}
\email{WLformath61@163.com}

\date{\today}


\begin{abstract}
In this paper, we determine the Dirac series of the split real
group $E_{8(8)}$. By translation and cohomological induction we
reduce the problem to a finite calculation. We obtain $279$ fully
supported representations and $6{,}009$ strings. For each string we
specify which coordinates of the infinitesimal character may vanish
simultaneously. For part of the unitarity calculation we rely on the
results of the Atlas group for S.~D.~Miller's list.
\end{abstract}

\maketitle

\setcounter{tocdepth}{1}
\tableofcontents

\section{Introduction}\label{sec:intro}

Let $G$ be a connected linear simple real Lie group and $K$ a maximal
compact subgroup of $G$. We denote by $\widehat G$ the unitary dual
of $G$. For $X\in\widehat G$, let $\HD(X)$ be the Dirac cohomology
of the underlying Harish--Chandra module. Following Dong
\cite{DongFinite}, we call the set
\[
  \Gd=\{X\in\widehat G\mid\HD(X)\ne0\}
\]
the \emph{Dirac series} of $G$. We consider representations up to
infinitesimal equivalence.

Let $\widetilde K$ be the spin double cover of $K$ associated with
the isotropy representation. By Parthasarathy's Dirac inequality \cite{Parthasarathy}, to decide
whether $X\in\widehat G$ belongs to $\Gd$, we need to know whether
equality holds for some $\widetilde K$-type in the tensor product of
$X$ with the spin module. By Huang and Pand\v zi\'c \cite{HP},
we can recover the infinitesimal character of $X$ from any one
of the $\widetilde K$-types in $\HD(X)$.

In this paper we consider the split real group $G=E_{8(8)}$,
denoted by \texttt{E8\_s} in \atlas~\cite{AtlasSoftware}. The Lie
algebra of $K$ is of type $D_8$. As in the study of $E_{7(7)}$
and $E_{8(-24)}$ \cite{DDDLY,DDW}, we arrange the members of
$\Gd$ according to the support of the KGB element $x$ in the
normalized final parameter. See also \cite[Theorem~A]{DongFinite}.

We number the simple roots by $I=\{0,\ldots,7\}$. If the support
of $x$ is $I$, we call the representation \emph{FS-scattered}.
For a proper support $S$, we count a \emph{string} by its member
whose infinitesimal character has all the coordinates outside $S$
equal to one, as in \cite[\S5, p.~947]{DongCriterion}. In doing so,
we retain the character of the full fixed Cartan subgroup.
Our main result is as follows.

\begin{mainresult}\label{main:statement}
For $G=E_{8(8)}$, $\Gd$ consists of
\[
 279\ \text{FS-scattered representations}
       \quad\text{and}\quad 6{,}009\ \text{strings}.
\]
The numbers of strings with support of cardinality $0,1,\ldots,7$ are
\[
       135,\quad 288,\quad 462,\quad 735,\quad
       1{,}067,\quad 1{,}288,\quad 1{,}225,\quad 809 .
\]

We list the parameters in \texttt{series6288.csv} of \cite{E8Data}.
The first $279$ rows give the FS-scattered representations.
The other $6{,}009$ rows give the strings, comprising $40{,}039$
disjoint regions. Each member of $\Gd$ occurs exactly once.
\end{mainresult}

Let us explain how to read the table. For a string, let
$(x,\lambda_0,\nu)$ be the parameter at $\La_0$. We give $2\nu$
in the table. To obtain $\La$, we keep the coordinates of $\La_0$
on $S$ and choose a set $E$ of zeros among the available nodes
outside $S$. No two zeros of $\La$ may be adjacent, and $E$ must
contain none of the forbidden sets in the row. We let the remaining
coordinates outside $S$ run independently over the positive integers.
The corresponding parameter is
\[
             (x,\lambda_0+\La-\La_0,\nu).
\]
For instance, consider the string \texttt{x176c0} in \cite{E8Data}.
Here $S=\{6\}$. We may put $\La_5=0$ or $\La_7=0$, but we cannot
put $\La_5=\La_7=0$, although the nodes $5$ and $7$ are not
adjacent. We shall see in Proposition~\ref{thm:walls} why one
has to consider these two walls together. We shall also see in
Table~\ref{tab:pairs} that three pairs of strings have the same
$(x,\nu)$ and differ in the finite character.

We start with all the regular integral parameters at $\rho$.
For Langlands parameters, characters and invariant Hermitian forms
we use \cite{AdC,ALTV,AtlasSoftware,Atlas}. The Atlas group has
independently verified the unitarity of the $3{,}075{,}281$
representations in S.~D.~Miller's list for split $E_8$
\cite{AtlasDual}. We use this result for $4{,}132$ entries.
We do not assume that Miller's list exhausts the unitary dual in
the fundamental parallelepiped. One can reproduce our tables by
running \texttt{reproduce.py} in \cite{E8Data}.

\section{Dirac weights for the pair \texorpdfstring{$(E_8,D_8)$}{(E8,D8)}}\label{sec:weights}

\subsection{Conventions}
Let $\g=\fk\oplus\p$ be the complexified Cartan decomposition.
We fix a Cartan subalgebra $\ft$ of $\fk$ and normalize the invariant
form so that each root has squared length two. With respect to an
orthonormal basis $e_1,\ldots,e_8$, we take the following simple
roots for $\g$.
\[
 \alpha_0=\tfrac12(e_1-e_2-e_3-e_4-e_5-e_6-e_7+e_8),\qquad
 \alpha_1=e_1+e_2,\qquad \alpha_i=e_i-e_{i-1}\quad(2\le i\le7).
\]
We follow the numbering in \atlas~\cite{AtlasSoftware}. The nodes
$0,2,3,4,5,6,7$ form a chain, and $1$ is joined to $3$.
Put $X=Q(E_8)=P(E_8)$. We denote the fundamental weights by
$\omega_i$ and write $[a_0,\ldots,a_7]=\sum a_i\omega_i$.
For binary coordinates we often omit the brackets and commas,
as in $\texttt{10010101}$.

We choose a positive system for the compact Cartan such that all
simple roots of $E_8$ are noncompact. Among the $120$ positive roots, the $56$ of even height
are compact. We order the compact simple roots as follows.
\begin{equation}\label{eq:compact}
\begin{aligned}
 &\alpha_0+\alpha_2,\quad \alpha_1+\alpha_3,\quad
 \alpha_2+\alpha_3,\quad \alpha_3+\alpha_4,\\
 &\alpha_4+\alpha_5,\quad \alpha_5+\alpha_6,\quad
 \alpha_6+\alpha_7,\quad \alpha_1+\alpha_2+\alpha_3+\alpha_4 .
\end{aligned}
\end{equation}
The subscript $K$ on a tuple means fundamental weights for
\eqref{eq:compact}. Denote the two half sums by $\rho,\rho_c$. Then
\[
 \rho=\texttt{11111111},\quad \rho_c=\texttt{10010101},\qquad
 \norm{\rho}^2=620,\quad \norm{\rho_c}^2=140.
\]
The group $K$ is the quotient of $\Spin(16)$ by the kernel of the
half-spin representation on $\p$. Its highest weight is
$\beta=[0,0,0,0,0,0,1,0]_K$. Thus $X=Q(D_8)\sqcup(\beta+Q(D_8))$.

Write $W,W_K$ for the Weyl groups, and put
$\wm=\{w\in W\mid w\rho\text{ is compact dominant}\}$.
Apply \cite[Theorem~4.2.2, p.~77]{HPbook} to the trivial
representation of the compact dual and its equal-rank subgroup $K$.
The linear term of the Dirac operator vanishes on the trivial
representation. The cubic term vanishes since $[\p,\p]\subseteq\fk$.
Thus the two kernels in that theorem are the half-spin modules
themselves, and we obtain
\begin{equation}\label{eq:spin}
 \mathbb S^\pm=\bigoplus_{\substack{w\in\wm\\ \det w=\pm1}}
 E_{\sigma_w},\qquad \sigma_w=w\rho-\rho_c .
\end{equation}
Here $E_\mu$ denotes a simple compact module of highest weight $\mu$.

The $135$ summands all have weights in $X$.
We use the orientation with $\rho-\rho_c$ in the plus part and
suppress the common genuine character on the spin cover.

\subsection{Equality in Dirac's inequality}
For an orthonormal basis $Z_i$ of $\p$ let
$D=\sum_i Z_i\otimes Z_i\in U(\g)\otimes C(\p)$, with Clifford
convention $Z^2=-(Z,Z)$. Recall that
\[
 \HD(X_0)=\ker D/(\ker D\cap\operatorname{im}D),\qquad
 \DI(X_0)=\HD^+(X_0)-\HD^-(X_0)
\]
on $X_0\otimes\mathbb S$. The index also equals
$X_0|_K\otimes(\mathbb S^+-\mathbb S^-)$ in the completed character
ring. If $X_0$ has infinitesimal character $\La$, Parthasarathy's
formula gives the following scalar for $D^2$ on the
$E_\gamma$-isotypic subspace, without any unitarity assumption.
\begin{equation}\label{eq:square}
                  \norm{\gamma+\rho_c}^2-\norm{\La}^2 .
\end{equation}
See \cite{HP,Parthasarathy}. For a unitary module $D$ is
self-adjoint. For a member of the Dirac series,
$\gamma+\rho_c\in W\La$ for some $\gamma$ by \cite[Theorem~2.3]{HP}.
Since every actual $K$-type and every weight in \eqref{eq:spin}
belongs to $X$, we have $\gamma\in X$. Thus $\La$ is real integral. Put
\[
 \HH(\La)=\{\gamma\mid \gamma+\rho_c\in W\La,\quad
                       \gamma\text{ compact dominant integral}\}.
\]
Suppose that $X_0$ is unitary. For each $\gamma\in\HH(\La)$,
we see from \eqref{eq:square} that $D$ vanishes on the entire
$E_\gamma$-isotypic subspace of $X_0\otimes\mathbb S$.
By tensor product reciprocity, $\HD(X_0)\ne0$ if and only if
some $K$-type of $X_0$ occurs in
$E_\gamma\otimes(\mathbb S^\pm)^*$ for some $\gamma\in\HH(\La)$
and some choice of sign. We use the same argument for an equal-rank
Levi subgroup, with its own roots and the prescribed central character.

Let $\dom_K$ mean passage to the compact dominant chamber. The spin
norm of $E_\mu$ is
\[
 \norm{\mu}_{\rm spin}=\min_{w\in\wm}
          \norm{\dom_K(\mu-\sigma_w)+\rho_c}.
\]
Since $w_0(K)=-1$, by the PRV theorem \cite{PRV} we have
$E_{\dom_K(\mu-\sigma_w)}\subset E_\mu\otimes E_{\sigma_w}$.
Thus, for a unitary $X_0$, it suffices to find one $K$-type
$E_\mu$ of $X_0$ and one $w$ for which \eqref{eq:square} vanishes
on this constituent. On the other hand, a negative value on any
occurring constituent rules out unitarity.

\subsection{The zero labels}
Let $X_0\in\Gd$ and put $Z=\{i\in I\mid\La_i=0\}$. Suppose two
nodes in $Z$ are adjacent. Then we have a root subsystem of type
$A_2$ orthogonal to $\La$.
In every translate of this subsystem at least one of its three
positive roots is compact, by additivity of the grading modulo
two. Thus no $W$-translate of $\La$ is compact regular, contrary
to $\HH(\La)\ne\varnothing$. Hence $Z$ is independent.
In that case the singular roots are exactly $\pm\alpha_i$ for
$i\in Z$. The diagram has $58$ independent subsets, counted by
$1+8t+21t^2+21t^3+7t^4$ according to size.

\section{The support and its forced zero coordinates}\label{sec:support}

\subsection{Parameters}
Use the normalized final parameters of \cite{ALTV,Atlas}. Thus $x$
is a KGB element, $\thx$ the induced involution on the abstract
Cartan, $\lambda\in X+\rho=X$, and $\nu$ is in the negative
eigenspace. For a dominant integral infinitesimal character we have
\begin{equation}\label{eq:parameter}
 \La=\tfrac12(1+\thx)\lambda+\nu,\qquad
 \lambda=\La+t,\qquad 2\nu=(1-\thx)\La,\qquad
 [t]\in\frac{X\cap\ker(1+\thx)}{(1-\thx)X}.
\end{equation}
Indeed the local character is specified by the restriction of
$\lambda-\rho$ to the whole fixed Cartan, with character lattice
$X/(1-\thx)X$. Retaining only the differential may identify
different representations. In the tables we encode $[t]$ by the
least nonnegative integer representing $t$ modulo $2$ and the image
of $1-\thx$, with bit $i$ for coordinate $i$. This comparison is
exact on anti-invariants. If $d=(1-\thx)u+2v$ is anti-invariant, then
$\thx v=-v$ and $2v=(1-\thx)v$.

Let $S=\supp(x)$, in the sense of \cite{DongCriterion}. Here the
based involution is trivial and $S$ is the smallest subset for which
$\thx\in W_S$. We use the following geometric description. For a flag
$y$ in the orbit of $x$, the projection to parabolics of type $J$
has the same value at $y$ and $\theta y$ if and only if $S\subset J$.
Indeed one may use a $\theta$-stable Cartan in the Borel. The two
flags have relative position $\thx$, and their projections agree
exactly when this relative position belongs to $W_J$. The projected
parabolic is then $\theta$-stable and its $K_{\C}$-orbit is closed.
Here $K_{\C}$ denotes the complexification of $K$.

\subsection{Lowering one coordinate}
For our purpose we need to know which coordinates of $\La$ are
bounded by one. We apply the argument of Davis and Mason-Brown
\cite{DMB} to the orbit of the given parameter $x$.

\begin{lemma}\label{lem:lower}
Let $X_0$ be irreducible unitary of real dominant infinitesimal
character $\La$ and $\mM$ its simple twisted Harish--Chandra sheaf
with nonzero sections. If $\La_i\ge1$ and
$\Gamma(\mM(-\omega_i))\ne0$, then $i\notin S$. In particular
$\La_i\le1$ for $i\in S$.
\end{lemma}
\begin{proof}
We use dominant localization \cite[Theorem 2.1]{DMB} and the
identification of the supporting orbit with the normalized final
orbit, including the singular case \cite[\S9.1, after Definition 9.1]{DV}.
Suppose that $i\in S$. Let $y$ be a point of the orbit of $x$.
We project to the partial flag variety of type $I\setminus\{i\}$.
By the preceding observation, $y$ and $\theta y$ have distinct images.
The very ample bundle for $\omega_i$ on this partial flag has a
section $s$ nonzero at the former and zero at the latter. After
choosing the involutive linearization, $s+\theta s$ and $s-\theta s$
are both nonzero at the first image.

Normalize the lowest nonzero Hodge piece to be $F_0$. Tensoring
by the integral line bundle gives the filtration
$F_p(\mM(-\omega_i))=(F_p\mM)(-\omega_i)$.
The twist $\mM(-\omega_i)$ is simple and its parameter is dominant.
It is generated by global sections. Indeed their span over
the structure sheaf is nonzero, is $K_{\C}$-equivariant and
is stable under the infinitesimal action by the product rule.
Together with functions this action generates the sheaf of
twisted differential operators. Hence the span is the whole
twist, even if its parameter is singular. By
\cite[\S2.3, Theorem~2.3]{DMB} the lowest piece
$(F_0\mM)(-\omega_i)$ is globally generated as a sheaf of modules
over the structure sheaf. This coherent sheaf has nonzero fiber
at $y$. Indeed, it generates the simple twist as a module over
the twisted differential operators, so its support contains the
supporting orbit. Now apply Nakayama's lemma. Choose a global eigensection
nonzero at $y$. This is possible since the involution
is inner, represented by an element of $K$ of order two, and the
filtration is equivariant. Multiplication by the two sections above
gives nonzero sections of both signs in $F_0X_0$. This contradicts
the Hodge criterion \cite[Theorem 2.5]{DMB}. When $\La_i>1$,
\cite[Lemma~3.2]{DMB} gives global generation of the twist
and hence the required nonvanishing. This is the step used in
the proof of \cite[Theorem~3.1]{DMB}.
\end{proof}

\subsection{Translation from \texorpdfstring{$\rho$}{rho} to the walls}
Put $a_Z=\rho-\delta_Z$ where $\delta_Z=\sum_{i\in Z}\omega_i$.
For a fixed $(x,[t])$ let $J_\rho$ be the regular lift in
\eqref{eq:parameter} and $\mN$ its simple sheaf. Denote by $U$ the
complement of the $\tau$-invariant of $J_\rho$ in $I$. Thus $i\in U$
when translation to the $i$-th simple wall is nonzero.

\begin{lemma}\label{lem:survive}
For every $Z\subset I$, including a set containing an edge, one has
\[
 \Gamma(\mN(-\delta_Z))\ne0\quad\Longleftrightarrow\quad Z\subset U.
\]
In case of nonvanishing the normalized orbit and relative class are
$x$ and $[t]$.
\end{lemma}
\begin{proof}
Put $\delta=\delta_Z$ and $\xi=\rho-\delta$. Let $V_\delta$ be
the finite-dimensional representation of highest weight $\delta$.
From the lowest weight line of $V_\delta^*$ we obtain the subbundle
$\mathcal O(-\delta)$ of the trivial bundle with fiber $V_\delta^*$.
We filter the quotient by weights $-\delta+\eta$, where $\eta$ is a
nonzero sum of simple roots with nonnegative integral coefficients.
We can tensor this filtration with $\mN$
since the quotients are locally free. With the diagonal differential
action the corresponding factors have infinitesimal character
$\xi+\eta$. As in the proof of \cite[Lemma~3.2]{DMB}, the Casimir separates every
one of these characters from $\xi$, since
\[
       \norm{\xi+\eta}^2-\norm{\xi}^2=2(\xi,\eta)+\norm{\eta}^2>0.
\]
By left exactness the entire $\xi$-primary part of
$V_\delta^*\otimes J_\rho$ therefore lies in the sections of the
subobject. Those sections already have character $\xi$. They realize
translation to $\xi$ as in \cite[(16.8f)]{ALTV}. By
\cite[Corollary~16.9(3)]{ALTV}, the translation is nonzero precisely
when $Z\subseteq U$. The twist leaves the orbit unchanged and
subtracts $\delta$ from the fixed-Cartan character. Hence $t$ is
unchanged. Conversely, every normalized final parameter at $\xi$
comes from precisely one surviving regular parameter in this way,
by \cite[Corollary~16.9(4)--(5)]{ALTV} and \cite[\S9.1]{DV}.
\end{proof}

We recall how to determine $U$. We include complex ascents and
noncompact imaginary roots, and omit complex descents and compact
imaginary roots. For a real simple root the condition is
\[
       \pair{\rho_r(x)-t}{\alpha_i^\vee}\equiv0\pmod2,
\]
where $\rho_r(x)$ is the half sum of the positive real roots.
These are the nonzero, finality and normalization tests of
\cite[Theorem~6.1(4)--(6)]{ALTV}, \cite[Proposition 9.4]{DV} and \cite{Atlas}.
For independent zeros every positive singular root is simple, so
these are all the tests. For general zeros we use
Lemma~\ref{lem:survive}, without assuming compact regularity.

\begin{proposition}\label{prop:zero}
For a member of the Dirac series the labels on $S$ are binary and
their zero set is precisely $S\cap U$. In particular, if $S=I$,
the regular lift admits at most one infinitesimal character.
\end{proposition}
\begin{proof}
By integrality and Lemma~\ref{lem:lower}, the coordinates on $S$
are either zero or one. We first consider $\La=a_Z$. By
Lemma~\ref{lem:survive}, $Z\subseteq U$ and the corresponding sheaf
is $\mN(-\delta_Z)$. Suppose that $i\in S\cap U$ and $i\notin Z$.
Applying the same lemma to $Z\cup\{i\}$, we still get nonzero
sections after twisting by $-\omega_i$. This contradicts
Lemma~\ref{lem:lower}. Note that we need this argument even when
$Z\cup\{i\}$ contains adjacent nodes. For arbitrary positive
exterior labels we reduce to $a_Z$ by Proposition~\ref{prop:domain}
below, whose proof is independent of the present proposition.
\end{proof}

\section{Strings and their boundary values}\label{sec:strings}

\subsection{Reduction to one point on each face}
Fix $(x,[t])$ with $S\subsetneq I$. Suppose the prescribed internal
zero set is $A\subset S$. Let $E$ denote the exterior zeros. Put
\[
 Z=A\cup E,\qquad T=S\cup E,\qquad B=I\setminus T .
\]
Consider the region
\begin{equation}\label{eq:domain}
 \La=a_Z+\sum_{j\in B}(n_j-1)\omega_j,\qquad n_j\in\Z_{\ge1}.
\end{equation}
We require that $Z$ be independent and that the parameter be normalized
and final. The labels on $S\setminus A$ are one. The shifts in
$\lambda$ are the same as those in $\La$, and $\nu$ is constant since
$\thx\in W_S$. In particular the representative $\lambda$ may be
reduced modulo $(1-\thx)X$ after the shift.

For $J\supset S$ take the parabolic $\fq_J=\fl_J+\fu_J$ from the
projection of the same flag to type $J$. Put $r_J=\rho-\rho_J$ in
adapted coordinates. For the inverse image $x_J$ in the Levi the
inducing parameter and its infinitesimal character are
\begin{equation}\label{eq:levi}
             (x_J,\lambda-r_J,\nu),\qquad \La_J=\La-r_J .
\end{equation}
In particular $(\lambda-r_J)-\rho_J=\lambda-\rho$. No integrality of
$r_J$ as a separate character is needed. Denote this module by $V_J$.
For $J=S$ this is the usual construction of \cite[Theorem 2.4]{DongCriterion}.
For larger $J$ the same assertion follows by restricting to the fiber
over the closed projected orbit \cite[Proposition 2.2]{DMB}. Spreading
the simple fiber sheaf and taking closed direct image recovers the
ambient sheaf. By \cite[Proposition 8.4]{DV} the global sections are
obtained by cohomological induction in degree $\dim(\fu_J\cap\fk)$.
The inducing sections are nonzero since their induction is nonzero,
and irreducible by dominant localization in the Levi.

\begin{proposition}\label{prop:domain}
Unitarity and membership in $\Gd$ are constant on
\eqref{eq:domain}. Both may be decided at $a_Z$. Distinct tuples
$(x,[t],Z,(n_j)_{j\in B})$ give inequivalent modules.
\end{proposition}
\begin{proof}
We take $J=T$. Each root in $\fu_T$ has a positive coefficient
at some node in $B$. Hence we are in the good range. The center
of $L_T$ is compact. For $j\in B$, $\omega_j$ is integral for
the actual Cartan and
annihilates the derived coroots of the Levi. Hence it defines a
unitary character of the connected Levi. One can see the lattice
assertion by restricting to a compact Cartan and descending the
character through the derived group, whose maximal torus is generated
by the coroot tori of $T$. Twisting $V_T$ by these characters
preserves unitarity and translates the Dirac weights by the same
differentials. Finality is unchanged.

For $T\ne I$ the good range theorem
\cite[Theorems 1.2 and 1.3]{Vogan}, \cite[Theorem 2.2(v), p.~940]{DongCriterion}
gives the equivalence of unitarity. If $V_T$ is nonunitary, this
already excludes the whole region. We compare Dirac cohomology
only when $V_T$ is unitary. Choose compatible compact positive systems.
If $\eta+\rho_{c,T}=v\La_T$ is a Levi Dirac weight shifted by the
compact half sum, $v\in W_T$, the output shift is
\begin{equation}\label{eq:indshift}
 \eta+\rho(\fu_T\cap\p)+\rho_c
       =v\La_T+r_T=v\La.
\end{equation}
This is the normalized compact induction formula of \cite[Theorem~B]{DH},
in the form of \cite[Theorem 2.3 and (19)]{DongCriterion}. The compact roots
inside the Levi are regular by hypothesis. The remaining positive
compact roots pair strictly positively with $v\La$ since $v^{-1}$
preserves the roots of the nilradical. Thus no constituent is lost.
When $T=I$ the region is a point. Finally the dominant character
determines $Z$ and the positive labels. At that character equality
of normalized parameters is precisely equality of $x$ and $[t]$
by \eqref{eq:parameter}.
\end{proof}

The choice of $L_T$ instead of $L_S$ is important here. If
unitarity fails at the interior, we still have to examine the
walls. For each $E$ we can do this in the good range by adjoining
the nodes of $E$ to $S$.

\subsection{Simultaneous vanishing of exterior coordinates}
We call $a_A$ the interior point of the family, meaning that all
exterior coordinates are one. In the following statement the interior
point belongs to the Dirac series. For each distinct interior
cohomology weight choose $w\in\wm$ with
$\gamma_w+\rho_c=w a_A$. Write
\[
                C_w=\{i\in I\mid w\alpha_i\text{ is noncompact}\}.
\]
A choice of $w$ exists by compact regularity. Two choices for the
same weight differ on the right by $W_A$, which fixes every exterior
fundamental weight. Moreover, $W_A$ fixes $\alpha_i$ for every
admissible exterior zero $i$, since $i$ is not adjacent to $A$.
Thus we need only one representative per weight, even if the
noncompact labels at other exterior nodes depend on the choice.

\begin{proposition}[Simultaneous walls]\label{thm:walls}
Suppose the interior belongs to $\Gd$. A normalized final parameter
in the region \eqref{eq:domain} belongs to $\Gd$ if and only if
$A\cup E\subseteq C_w$ for at least one of the above interior weights.
\end{proposition}

\begin{proof}
At $a_A$ the canonical induction from $L_S$ is good. Hence $V_S$ is
unitary and all its Dirac summands survive. Vary its central character
by $-\sum_{e\in E}\omega_e+\sum_{j\in B}(n_j-1)\omega_j$. This is
again an actual unitary twist. The canonical induction is now weakly
good, with nonzero output by finality. The forward unitarity assertion
of \cite[Theorem~2.2(iv), p.~940]{DongCriterion} applies. The compact
induction formula of \cite[Theorem~B, p.~39]{DH} has the shift
\eqref{eq:indshift} with $S$ in place of $T$. Indeed, the twist
by $-\rho(\fu_S\cap\p)$ in \cite[Theorem~2.3]{DongCriterion}
combines with the normalizing weight $2\rho(\fu_S\cap\p)$ of
compact induction to give $\eta+\rho(\fu_S\cap\p)$ in the
regular dominant case, as in \cite[(19)]{DongCriterion}.

We fix the closed flag defining the parabolic and let $u$ take
the adapted coordinates at this flag to the fixed compact chamber.
We may use the same $u$ for all the inducing weights. Indeed,
the positive compact roots in the Levi are fixed
by the choice of its chamber, and the other positive compact
roots lie in the nilradical. In adapted coordinates each shifted
Levi weight has the form $v(a_A-r_S)$ with $v\in W_S$.
As $W_S$ fixes $r_S$, its shifted output at the interior is
$uv a_A$. This weight is strictly compact dominant. Any lift $w$
of it differs from $uv$ on the right by an element of
$\operatorname{Stab}_W(a_A)=W_A\subset W_S$.
Consequently every summand undergoes the same translation
\begin{equation}\label{eq:commonshift}
       w\La-w a_A=u(\La-a_A),
\end{equation}
since the difference on the right before applying $u$ is a
linear combination of exterior fundamental weights.
In the fixed compact chamber $w\La$ is weakly dominant since
$w\in\wm$. By the Borel--Weil--Bott theorem \cite{Bott}, a
compact-singular shifted weight gives zero in every degree,
whereas a compact-regular one contributes $E_{w\La-\rho_c}$.
By independence of $Z$ the only singular roots of $\La$ are
$\pm\alpha_i$ for $i\in Z$. Hence $w\La$ is compact regular
if and only if $Z\subseteq C_w$. By \eqref{eq:commonshift} this
condition is independent of the representative. Since we are
considering ordinary Dirac cohomology, one nonzero summand suffices.
\end{proof}

\section{The finite calculation}\label{sec:finite}

\subsection{Enumeration from the regular blocks}
For \texttt{E8\_s} we have $320{,}206$ KGB elements. At $\rho$
there are three integral blocks \cite{AdC,ALTV,Atlas}, of sizes
$1$, $73{,}410$ and $453{,}060$, respectively. Of the $526{,}471$
parameters, $479{,}079$ have full support. For each parameter we
record $x$, $\thx$, the class of $\lambda-\rho$, $S$ and $U$.
Here $\lambda=\rho+t$ in the notation of \eqref{eq:parameter}.

We can count the possible characters over each $x$ without forming
the blocks. Put $X_x^-=X\cap\ker(1+\thx)$ and
$d_x=(8-\operatorname{tr}\thx)/2$. Then
\begin{equation}\label{eq:fibre-cardinality}
 \left|X_x^-/(1-\thx)X\right|
       =2^{d_x-\operatorname{rank}_{\mathbb F_2}(1-\thx)}.
\end{equation}
Indeed, $X_x^-$ is saturated of rank $d_x$, and
$2X_x^-\subseteq(1-\thx)X\subseteq X_x^-$. Reducing modulo two
therefore identifies $X_x^-/2X_x^-$ with a subspace of $X/2X$.
The subspace to be divided out is the image of $1-\thx$. For the
involutions of \texttt{E8\_s} we find
\[
\begin{array}{c|rrrrr}
 \text{classes over }x&1&4&16&64&256\\ \hline
 \text{number of }x&269{,}055&47{,}250&3{,}780&120&1 .
\end{array}
\]
The weighted sum is $526{,}471$. More precisely, for each $x$ we
lift every recorded class to $X_x^-$, reduce it modulo the image
above and check that the resulting distinct classes exhaust
\eqref{eq:fibre-cardinality}. Thus agreement of the totals is
only one of the checks.

We checked the calculations below using the programs in
\cite{E8Data} with \atlas\ 2.0 (Axis 2.1), revision \texttt{936c9b4ac949}
\cite{AtlasSoftware}. We enumerate the three blocks with
\texttt{regular.at} and compare the parameters with the entries in
\texttt{regular.csv.gz} by means of \texttt{check\_regular.py}.
For the full revision and the sources of the data, see
\texttt{sources.json}.

For each regular parameter we proceed as follows.
\begin{enumerate}
\item We put $A=S\cap U$. If $A$ contains two adjacent nodes,
we discard the parameter. If $S=I$, the only possible infinitesimal
character is $a_A$.
\item For $S\ne I$ we take all $E\subseteq U\setminus S$ such that
$A\cup E$ is independent. For each $E$ we keep the relative
character in \eqref{eq:parameter} and put $\La=a_{A\cup E}$.
We record $B=I\setminus(S\cup E)$ as well.
\item We translate to $a_Z$, where $Z=A$ for $S=I$ and $Z=A\cup E$
otherwise. We normalize the translated parameter and compare
$(x,[t],\La)$ with the proposed entry. We also check $\nu$ and
the class of $\lambda$ modulo $(1-\thx)X$.
\end{enumerate}

In Table~\ref{tab:reduction}, we first count all independent
subsets $Z$ of $U$ for each regular parameter. By
Proposition~\ref{prop:zero}, we need only retain those with
$Z\cap S=S\cap U$. We use \texttt{census.py} for this count and
\texttt{full.at} and \texttt{proper.at} for the translations
\cite{E8Data}.

\begin{table}[!htbp]\centering\small
\caption{Reduction of the two support ranges}\label{tab:reduction}
\begin{tabular}{@{}lrrrr@{}}
\toprule Support & Before & Removed by Prop.~\ref{prop:zero} & Retained & Positive\\
\midrule
Full   & 6,527,396 & 6,397,003 & 130,393 & 279\\
Proper &   763,586 &   691,893 &  71,693 & 40,039\\
\bottomrule
\end{tabular}
\end{table}

The available exterior nodes in the classification table are
the $i\in U\setminus S$ for which $A\cup\{i\}$ is independent.
The nonzero translation in Lemma~\ref{lem:survive} and its
unique regular lift ensure that this enumeration includes each
possible parameter at $a_Z$ exactly once.

\subsection{Unitary representations in Miller's list}
S.~D.~Miller kindly supplied us with the file
\nolinkurl{candidate_for_all_unitary_alcoves.at}.
To match parameters we use $x$, the class of $\lambda-\La$, $\nu$ and
$\La$ as in \eqref{eq:parameter}. In this way we identify $279$
parameters of full support and $3{,}853$ interior parameters of
proper support whose unitarity is known by \cite{AtlasDual}.
For each of these parameters we give the line number and the
digest of the corresponding entry in
\texttt{unitary\_input4132.csv} of \cite{E8Data}. We make no
inference about a parameter from its absence from Miller's list.

\subsection{Indefinite forms}\label{sec:signs}
Let $J=I$ or $S\cup E$ and put $K_J=K\cap L_J$.
We shall use the ordinary character and the signature character
of an irreducible module for $L_J$. Two coefficients of each
character will suffice to disprove unitarity. We shall also
determine the signatures on the corresponding multiplicity spaces.
For this purpose we distinguish two bases.
For a final discrete parameter $t$
write $b_t$ for the restriction to $K_J$ of the corresponding
tempered representation at continuous parameter zero, and $E_t$
for its unique lowest type. In increasing order of height,
\begin{equation}\label{eq:compact-triangle}
 b_t=E_t+\sum_{u>t}m_{ut}E_u .
\end{equation}
Here the height of the final compact parameter with doubled
discrete differential $U$ is $\pair{U}{\rho_J^\vee}$.
The lowest type occurs once. We use the lowest type correspondence
and the inverse branching formula of
\cite[Theorems~11.9 and 16.6]{VoganBranch}. The inverse columns
express the $E_t$ in terms of the $b_u$. Ties in height are
ordered by the KGB number and then by the canonical discrete
weight. The coefficient of $b_t$ in a character need not be the
multiplicity of $E_t$.

\smallskip
\noindent\textit{The two character calculations.}
Use columns for the irreducibles and rows for the standard modules.
At a fixed real infinitesimal character let $A(q)$ be the
Kazhdan--Lusztig--Vogan character matrix, including the length
sign $(-1)^{\ell_j-\ell_i}$ in entry $ij$. At a singular character
we first attach the signs to the regular rows and then translate
the standards, collecting the terms on the same final row
\cite[Corollary~16.9]{ALTV}. Here we need a polynomial identity,
since translation at $q=1$ alone would say nothing about the
signature. Let $P$ denote the signed regular character matrix,
$Q=P^{-1}$, $C$ the translation matrix on standards and $B$ the
set of surviving indices. Then
\[
      (CP)_{*,B^c}=0,\qquad
      A(q)=(CP)_{*,B}=(Q_{B,B})^{-1}.
\]
Indeed, for a singular simple root the corresponding descent
columns, with the row signs removed, span the Hecke eigenspace
with eigenvalue $q$. Its local basis is independent of $q$.
At $q=1$ the same columns are still a basis by triangularity.
Thus $C$ kills their signed span for all $q$, since it kills
that span at $1$. The second identity follows from $CPQ=C$ and
$C_{*,B}=1$. The identification of $Q_{B,B}$ uses
\cite[Corollary~18.12]{ALTV}. We give the local relations
in \texttt{SIGNATURES.md} of \cite{E8Data}.
For the ordinary character we use
$A(1)$. For the form we evaluate $a+bs$, $s^2=1$, at $s=-1$.
This gives the difference of the positive and negative
multiplicities. Write
\[
 R_{jj}=(-1)^{\ell_j},\qquad O_{jj}=\mathrm i^{o_j},\qquad
 M=O A(-1)O^{-1},
\]
where $o_j$ is the orientation number in
\cite[Definition~20.5]{ALTV}. The orientation differences in
nonzero entries are even. Thus the orientation factors here are signs.

For clarity, consider one reducibility point on a radial deformation.
Let $F^+$ consist of the $c$-invariant signatures of the graded
standards at the point, and $F^-$ of their values just inside it,
towards zero continuous parameter. We use the normalization of
\cite[Corollary~20.13]{ALTV}. The irreducible signatures at the
point are the columns of $F^+M$. By \cite[Theorem~21.5]{ALTV}
the change in column $j$ is twice the contribution of the rows
of $M^{-1}e_j$ of length parity opposite to $\ell_j$. The graded
value is the outward value. Consequently
\[
 F^+-F^-=F^+M(M^{-1}-RM^{-1}R),\qquad
 F^+M=F^-RMR .
\]
Thus at the initial endpoint we use $RMR$. At an intermediate
point with incoming vector $v$ we solve $Mw=v$ by triangular
substitution. The coefficient to add on the inward side in row
$i$ is
\begin{equation}\label{eq:jump}
 \bigl((RMR-M)w\bigr)_i
 =\sum_j\bigl((-1)^{\ell_i-\ell_j}-1\bigr)M_{ij}w_j .
\end{equation}
This treats simultaneous reducibility at one point in one solve.
After the initial step we use only points strictly between the
endpoints. The term at zero continuous part is obtained by
restriction. These are the operations of \texttt{forms.hpp}
in \cite{E8Data}.

We make the passage from $c$-invariance to invariance before
comparing coefficients. Choose one closed flag $b$ in the fiber
for $L_J$. In its coordinates put $h_b=\rho^\vee+f_b$, where
$f_b$ is the integral torus factor of \atlas\ and $\rho^\vee$
is for $G$. On each root space of $\fl_J$ we check that
$(-1)^{\pair{\alpha}{h_b}}$ is $1$ precisely for compact roots.
Hence $h_b(-1)$ implements the Cartan involution, is central in
$K_J$ and has square one. If $\kappa_t$ is the highest weight of
$E_t$ in this chamber, the relative factor for $b_t$ with respect
to $b_{t_0}$ is
\begin{equation}\label{eq:relative-phase}
           (-1)^{\pair{\kappa_t-\kappa_{t_0}}{h_b}} .
\end{equation}
Indeed, this is the ratio of the eigenvalues on the two lowest
types. By \cite[Corollaries~21.3 and 21.4]{ALTV} the corrected
coefficients multiply the ordinary restrictions of the tempered
representations with their positive forms. Only a common sign
remains. We check \eqref{eq:relative-phase} against the torus
calculation at each key used in the comparison.

\smallskip
\noindent\textit{The finite calculation.}
Write $\rho_J$ for the half sum in the Levi and set
$r_J=\rho-\rho_J$. We add $r_J$ to both the discrete weight
and the infinitesimal character of the Levi when using ambient
coordinates. Thus $d=\lambda_J-\rho_J=\lambda-\rho$. Put
\[
 U_y(d)=(1+\theta_y)(d+\rho_J),\qquad
 N_y(d)=\norm{U_y(d)+2r_J}^2 .
\]
Here $U_y(d)$ is twice the discrete differential. For an input
$(x,\lambda,\nu)$ of character $\La$ we retain the closed range
\begin{equation}\label{eq:normcut}
       N_y(d)\le b_0=\min\{\norm{(1+\thx)\lambda}^2+D,
                                  4\norm{\La}^2\}.
\end{equation}
The nonnegative integer $D$ and the width $w$ used below are
given for each parameter in \texttt{windows.gz} of \cite{E8Data}.

\begin{lemma}\label{lem:cuts}
The cut \eqref{eq:normcut} preserves the ordinary and the corrected
signature coefficients of every retained $b_t$. In an integral block
let $m$ be the greatest length of a column to be computed, and
$l_0$ the least length of a row satisfying \eqref{eq:normcut}.
For a column of length $l$ in the regular Hecke recursions used
here it suffices to keep the rows of length at least $l-w$ when
$w\ge\max(0,m-l_0)$.
\end{lemma}
\begin{proof}
At a fixed infinitesimal character a proper constituent of a
standard has strictly smaller continuous norm
\cite[(15.1e)]{ALTV}. The signature polynomials of the graded
pieces have support only on constituents of that standard.
Orthogonality of the discrete and continuous parts gives a
strict increase of the discrete norm. The central component is
fixed, so that the shift by $r_J$ changes the squared norm by a
constant. Each off-diagonal term in the inverse triangular
matrix is a sum over nonempty chains of the same kind. Thus in
both changes of basis, including the solve in \eqref{eq:jump},
a discarded term cannot contribute to a retained one.

Radial deformation preserves the discrete part, and normalization
by $W_J$ preserves its norm. It remains to check restriction to
$K_J$, including the restriction of standards discarded by the cut.
Write $\theta$ for the current involution and $U$ for the doubled
discrete differential. We claim that
\[
 \pair{U}{\alpha^\vee}\ge0
 \qquad\text{if }\alpha>0\text{ and }\theta\alpha>0 .
\]
Initially $U=(1+\theta)\xi$ with $\xi$ dominant for $L_J$.
At a complex step we have $\pair{U}{\alpha_i^\vee}\le0$ and replace
$(\theta,U)$ by $(\theta',U')=(s_i\theta s_i,s_iU)$.
Suppose $\alpha$ and $\theta'\alpha$ are positive. Unless one
of them is $\alpha_i$, their images under $s_i$ are positive
and we can apply the claim to $s_i\alpha$. In the exceptional
case the new pairing is $-\pair{U}{\alpha_i^\vee}$, since
$\theta'U'=U'$. An inverse Cayley transform at a real simple
root $\alpha_i$ replaces $\theta$ by $s_i\theta$ and leaves
$U$ unchanged. The only new pairing to check is that with
$\alpha_i^\vee$, which is zero. This proves the claim by induction.

In particular, a negative imaginary pairing cannot occur.
Compact singular terms vanish. Every surviving step preserves
$\norm{U+2r_J}$, since $W_J$ fixes $r_J$. This proves the first
assertion. See also the induction following \cite[(21.6)]{ALTV}.

We explain why we may combine inward limits taken along different
rays. Fix the discrete parameter and write $\eta+\nu$ for the
infinitesimal character, where only $\nu$ varies. Put
$\nu_\alpha=\pair{\nu}{\alpha^\vee}$ and define $\eta_\alpha$
similarly. At a dominant endpoint, $\nu_\alpha\ge0$ for every
positive real root. For a positive complex root $\alpha$,
dominance applied also to $\pm\theta\alpha$, with the sign chosen
to give a positive root, gives
\[
 \begin{cases}
 |\nu_\alpha|\le\eta_\alpha,& \theta\alpha>0,\\
 \nu_\alpha\ge|\eta_\alpha|,& \theta\alpha<0.
 \end{cases}
\]
The first inequality persists under contraction towards $\nu=0$
and on segments joining the contracted points.
Thus by \cite[Proposition~6.6(6)]{ALTV} we need only consider
the positive real roots and the positive complex roots in the
second line. For each such root, \texttt{bands.hpp} in \cite{E8Data}
counts the possible reducibility values strictly below $\nu_\alpha$.
If two endpoints have the same counts root by root, moving both
slightly inwards puts the two values for each root in the same
interval cut out by its candidate values. The strict count matters
when an endpoint itself lies on a wall. The first interval includes
zero for an even real coroot. For an odd one both pairings are
positive \cite[Proposition~6.6(1)]{ALTV}.
Since all these conditions are linear inequalities, the segment
joining the displaced points consists of irreducible standard
modules. We combine only the inward limits. The change at a wall
is given by \eqref{eq:jump}.

To see that the signatures agree along this segment, use the
compact picture of the standard modules $\pi_\nu$. Fix a common
lowest $K_J$-type $V$, which occurs once, and normalize the
$c$-invariant form to a fixed positive form on $V$
\cite[Propositions~6.6(2) and~10.7(5)]{ALTV}. At any point of the
segment the $K_J$-map
\[
  \mathcal U(\fl_J)\otimes V\longrightarrow \pi_\nu,\qquad
  D\otimes v\longmapsto\pi_\nu(D)v
\]
is onto by irreducibility. In any given isotypic component of
the domain choose finitely many vectors whose images form a basis
of the corresponding component at this point. In the compact
picture of parabolic induction the $K_J$-module is fixed and the
action of each element of $\fl_J$ is affine in $\nu$. Hence the
images remain a basis nearby. The entries of
the Gram matrix in this basis are sums of terms
\[
       (v_i,P_V\pi_\nu(D_i^{*_{c}}D_j)v_j)_V ,
\]
where $P_V$ is the $K_J$-equivariant projection onto $V$ and
$*_{c}$ is the anti-involution for the compact real form.
Thus the entries are continuous. The matrix is nonsingular since
the form is nondegenerate and distinct isotypic components are
orthogonal. Its positive and negative indices are locally constant,
hence constant along the segment.

The norm test is applied to the resulting standard rows.
Within the polynomial recursion we argue separately by length.
An elementary Hecke operator changes length by at most one.
A row of length at least $l-w$ can therefore use only rows
of length at least $(l-1)-w$ in the preceding column.
A correction with top length $k<l-w$ has no such row. For
$k\ge l-w$ its leading coefficient is read within the preceding
strip, and its own strip reaches down to $k-w\le l-w$.
If the recursion gives a sum of two columns of length $l$, we
separate them from the top down. At length $k$ the descent
relations use higher rows. The ascent equations at length $k+1$
involve rows of length at least $k$. In the compact imaginary
case the scalar equation at level $k$ is solved in increasing
degree. The contribution of unknown terms on that level starts
above the degree bound for the desired entry. A zero coefficient
in the sum forces both coefficients to vanish by nonnegativity.
The program stops without a decision if any entry remains
undetermined, even on the last retained level. See
\texttt{separate.hpp} and \texttt{SIGNATURES.md} of \cite{E8Data}.
This proves the strip assertion by induction. Finally, translation
of a standard to a singular character cannot increase its length.
Since $l-w\le l_0$ for $l\le m$, a missing row cannot enter the
required range.

At the initial character and at each new integral wall the
routine \texttt{mindepth} tests the width against the entire
block whenever a strip is used. At a nonintegral wall no length
cut is made.
\end{proof}

\smallskip
\noindent\textit{The determinant test.}
Write $a_u,c_u$ for the ordinary and signed coefficients of $b_u$,
with the correction \eqref{eq:relative-phase} made in $c_u$.
On an irreducible unitary module every nonzero invariant Hermitian
form is definite by Schur's lemma. Hence by \eqref{eq:compact-triangle}
and \cite[Corollary~21.4]{ALTV}, $c_u=\epsilon a_u$ for all $u$ with
one common sign $\epsilon$. To disprove unitarity it therefore
suffices to find two retained keys $v,t$ with
\begin{equation}\label{eq:minor}
              \Delta(v,t)=a_vc_t-c_va_t\ne0 .
\end{equation}
By Lemma~\ref{lem:cuts} the cut preserves all four coefficients.
No compact multiplicity is needed here. The vanishing of one
minor alone does not imply unitarity. To recover multiplicities
we order the union of the two retained supports as in
\eqref{eq:compact-triangle} and take the first disagreement.

\begin{lemma}\label{lem:recover}
Suppose the first key $t_0$ has $a_{t_0}=1$ and
$c_{t_0}=\epsilon=\pm1$. Let $t$ be the first key for which
$a_t\ne\epsilon c_t$. With the form positive on $E_{t_0}$, the
signature on the multiplicity space of $E_t$ is
\[
            (r_t-q_t,q_t),\qquad
            q_t=\frac{a_t-\epsilon c_t}{2}
                =-\frac{\epsilon}{2}\Delta(t_0,t),
\]
where $r_t$ is the ordinary multiplicity of $E_t$.
Both $r_t$ and $q_t$ are determined by the retained data.
\end{lemma}
\begin{proof}
Write $U_u$ for the doubled differential at a compact key $u$.
Put $U\preceq T$ if $T-U$ is a nonnegative integral combination
of the simple roots in $J$. In the inverse expansion of $E_u$
in the $b_v$ we claim that $U_u\preceq U_v$ for every term.
Let $z$ be the flag of the final compact parameter $u$, and
let $J_0$ consist of the simple roots in $J$ which are real for $z$.
If $\theta_z$ sent a complex simple root to a negative root, then
dominance and $\theta_z U_u=U_u$ would force the pairing of $U_u$
with that coroot to be zero. Normalization excludes a complex
descent at zero \cite[Proposition~9.4(1)]{DV}. Thus $\theta_z$
negates each simple root in $J_0$
and sends every other simple root in $J$ to a positive root
outside the subsystem on $J_0$, whose span is $\theta_z$-stable.
It follows that $w_{0,J_0}\theta_z$ preserves the positive system
in $J$. As it belongs to $W_J$, it is the identity.

Let $\rho_r$ be the half sum of the positive real roots in the
Levi. For $i\in J_0$, finality requires
$\pair{\lambda_J+\rho_r}{\alpha_i^\vee}$ to be even
\cite[Theorem~6.1(5)]{ALTV}. Since $\alpha_i$ is simple both in
the Levi and in its real root system,
\[
  \pair{\rho_J}{\alpha_i^\vee}=\pair{\rho_r}{\alpha_i^\vee}=1.
\]
Consequently $d_i=\pair{\lambda_J-\rho_J}{\alpha_i^\vee}$ is even.
Take $\chi=\sum_{i\in J_0}(d_i/2)\omega_i\in X$. Subtracting
$(1-\theta_z)\chi$ from $\lambda_J-\rho_J$ preserves its class
on the fixed Cartan and subtracts $d_i$ from each label on $J_0$.
Denote the resulting representative by $d$. Then $W_{J_0}$ fixes
$d$. For each flag $y$ in the fiber of this real Levi we have
$\theta_y\in W_{J_0}$. The initial increment in the corresponding
term of \cite[Theorem~16.6]{VoganBranch} is therefore
\[
 U_y(d)-U_z(d)=(\theta_y-\theta_z)\rho_J .
\]
This is a nonnegative integral combination of the simple roots
of $J_0$, since $\theta_z\rho_J=w_{0,J_0}\rho_J$ is antidominant
for $J_0$.

Vogan puts the negative roots in the nilradical
\cite[(11.6g)]{VoganBranch}. Thus the opposite nilradical in
\cite[Theorem~16.6]{VoganBranch} gives our positive exterior
factors. For a complex pair the two choices differ by
$(1-\theta_y)\alpha$ and define the same character on the fixed
Cartan. Each exterior factor adds either zero or
$\alpha+\theta_y\alpha$ to $U$, with both roots positive.
At a negative simple pairing the straightening rules replace
$U$ by $s_iU$ or $(U+s_iU)/2$. The increment is a nonnegative
integral multiple of $\alpha_i$ in either case. In the second
case the root is imaginary and $\pair{U}{\alpha_i^\vee}$ is even.
At a zero pairing the surviving terms keep $U$. Hence once
outside $U\preceq U_t$ no term can return. This proves the claim
for the inverse columns. The same order holds in the forward
expansion, since each term of a triangular inverse comes from a
chain of such steps.

For $J$-dominant final differentials $U\preceq T$ we have
\[
 \norm{T+2r_J}^2-\norm{U+2r_J}^2
          =(T-U,T+U)\ge0 ,
\]
since $r_J$ is orthogonal to the roots in $J$.
Thus every predecessor that can contribute to $E_t$ satisfies
\eqref{eq:normcut}, and likewise for $E_{t_0}$. In particular
$E_{t_0}$ occurs once and its sign is $\epsilon$ before normalization.
In the ordinary character minus $\epsilon$ times the signed
character, all coefficients at earlier predecessors of $t$ vanish.
By \eqref{eq:compact-triangle} the coefficient of $E_t$ in this
difference is $a_t-\epsilon c_t$. On the multiplicity space the
same difference is $r_t-((r_t-q_t)-q_t)=2q_t$.

To find $r_t$, write $E_u=\sum_v n_{vu}b_v$ and start with the
ordinary vector $(a_v)$. At each earlier pivot $u$ subtract
$r_u(n_{vu})_v$. The current coefficient at $u$ is $r_u$ since
$n_{uu}=1$. All other terms of the column have strictly greater
height. Thus at the height of $t$ we read the coefficient at the
exact key $t$, even when several keys have that height. The
routine \texttt{extract} performs this elimination inside
$U\preceq U_t$.
\end{proof}

Consider the record with identifier $605$ in
\texttt{signs\_proper85.csv.gz}. Here $x=2348$ and $J=\{1,2,3,4\}$.
At heights $9$ and $10$ the pairs $(a_u,c_u)$ are $(1,1)$ and
$(0,-2)$. Hence $\Delta(t_0,t)=-2$. Although $a_t=0$, the type
$E_t$ occurs once, with signature $(0,1)$. We checked both types
by branching the irreducible module and its form directly in
\atlas\ with \texttt{examples.at} \cite{E8Data}.

For all $29{,}842$ pairs in \texttt{windows.gz} we have
$a_{t_0}=c_{t_0}=1$. We obtain the following distribution.
\[
\begin{array}{l|rrrr|r}
 \Delta(t_0,t)&-2&-4&-6&-8&\text{total}\\ \hline
 \text{full support}&160&9&0&0&169\\
 \text{proper support}&28{,}867&675&118&13&29{,}673\\ \hline
 \text{total}&29{,}027&684&118&13&29{,}842
\end{array}
\]
Thus \eqref{eq:minor} excludes unitarity in every case.
Lemma~\ref{lem:recover} gives a positive direction in the first
multiplicity space and a negative direction in the second.
In $659$ cases the second space itself has both signs.
We find $a_t\ne r_t$ in $18{,}754$ cases, including $13{,}795$
with $a_t=0$.

We recomputed these pairs using the involutions and gradings of
\atlas\ 2.0. Of the $29{,}673$ proper-support cases, $21{,}831$
were computed in proper Levis and $7{,}842$ in $G$. The widths
$3,4,5,6,8$ were used in $3,1,101,3,2$ full-support cases,
respectively. The other $59$ and all proper-support cases used
the whole length range. The second key lies on the boundary of
\eqref{eq:normcut} in $226$ cases. The program \texttt{reproduce.py}
in \cite{E8Data} checks the recorded coefficients, phases and
bounds and evaluates \eqref{eq:minor}. To recompute the forms
and multiplicities one uses \texttt{restrict.cpp}.

\section{Full support}\label{sec:fs}

\subsection{Two tests involving lowest \texorpdfstring{$K$}{K}-types}\label{sec:bottomproof}
For the next two subsections put $h(\mu)=\norm{\mu+2\rho_c}^2$.
A $K$-type $E_\mu$ of a module is a lowest $K$-type if $h(\mu)$
is minimal among the $K$-types of the module. We shall use a
different height for branching in Section~\ref{sec:conclusion}.

\begin{lemma}\label{lem:pencil}
Let $E_\mu$ occur in an irreducible infinite-dimensional module.
Then $E_{\mu+n\beta}$ occurs for every $n\ge0$. Hence one strict
inequality
\[
       \norm{\dom_K(\mu+n\beta-\sigma_j)+\rho_c}^2<\norm{\La}^2
\]
excludes unitarity.
\end{lemma}
\begin{proof}
Let $e$ be a highest weight vector of $\p$. It is a root vector,
so $\operatorname{ad}(e)$ acts locally nilpotently on $U(\g)$.
If $e$ kills a nonzero vector, it acts locally nilpotently on the
module generated by that vector, hence on the whole module.
Here $K$ is connected. All its translates of $e$ would then act
locally nilpotently. Since $\p$ is irreducible, some of them form a
basis of $\p$. Together with a basis of $\fk$ these give an ordered
basis of $\g$ all of whose elements act locally finitely.
The Poincar\'e--Birkhoff--Witt theorem, applied one factor at a time
from the right, makes each cyclic module finite dimensional.
This contradiction proves injectivity of $e$. Apply $e^n$ to a
compact highest weight vector. The assertion about unitarity follows
from the PRV constituent and \eqref{eq:square}.
\end{proof}

\begin{lemma}\label{lem:mixed}
Suppose the infinitesimal character is real. Two actual lowest
$K$-types in different cosets of $Q(D_8)$ in $X$ exclude unitarity.
\end{lemma}
\begin{proof}
Let $s\in Z(K)$ implement the Cartan involution. It acts as $-1$ on
$\p$ and as $1$ on the compact root spaces. Its character on a type
$E_\mu$ is therefore determined by
$X/Q(D_8)=\{0,\beta\}$, with values $1,-1$, respectively.
If $(\, ,\,)$ were a positive invariant form, then
$(\pi(s)\,\cdot,\cdot)$ would be invariant for the compact real
form $\fk_0+i\p_0$. This follows by commuting $s$ past a real
infinitesimal generator in each summand. By
\cite[Proposition 10.7(5)]{ALTV} this latter form has the same
sign on all lowest types. The two prescribed signs contradict this.
\end{proof}

\subsection{Nonnegative action coefficients}\label{sec:actions}
We next use the action of $\p$ on a single $K$-type. For this
calculation we choose orthonormal coordinates for $D_8$ so that
$\rho_c=(7,6,5,4,3,2,1,0)$ and $\beta=\frac12(1,\ldots,1)$.
We denote by $\Phi$ the set of the $128$ weights obtained from
$\beta$ by changing an even number of signs. Put
\[
 B_\mu=\norm{\mu+\rho_c}^2+480-\norm{\La}^2,\qquad
 \mathcal D_\mu=\{\delta\in\Phi\mid\mu+\delta
                         \text{ is compact dominant}\}.
\]
For $\delta\in\mathcal D_\mu$ let $Q_\delta$ be the orthogonal
projection onto $E_{\mu+\delta}$ in $\p\otimes E_\mu$.
These are all the summands, each once, by the minuscule tensor rule.
For a unit highest weight vector $v$ and unit root vectors $e_\alpha$
of $\p$ put
\[
 p_{\alpha\delta}=\norm{Q_\delta(e_\alpha\otimes v)}^2,\qquad
 d_\delta=\frac{\dim E_{\mu+\delta}}{\dim E_\mu}.
\]

\newpage
\begin{proposition}\label{prop:local}
If $E_\mu$ occurs in a unitary module of character $\La$ and
$B_\mu>0$, zero belongs to the convex hull of the columns
\begin{equation}\label{eq:col}
 C_{\alpha\delta}=
 B_\mu\,\frac{p_{\alpha\delta}-p_{-\alpha,\delta}}{d_\delta}
       -(\mu,\alpha),\qquad \alpha\in\Phi .
\end{equation}
Only columns for which $E_{\mu+\delta}$ occurs are used.
One may retain just one row of each opposite pair.
\end{proposition}
\begin{proof}
We fix an isometric copy of $E_\mu$ in $X_0$. Since the action
$A:\p\otimes E_\mu\to X_0$ is $K$-equivariant, we have
$A^*A=\sum g_\delta Q_\delta$ with $g_\delta\ge0$. If $E_{\mu+\delta}$
does not occur in $X_0$, then $g_\delta=0$. This argument applies
to any copy of $E_\mu$. By Schur's lemma, the partial trace of
$Q_\delta$ over $\p$ is a scalar on $E_\mu$. Taking the trace once
more, we see that this scalar is $d_\delta$. In particular,
$\sum_\alpha p_{\alpha\delta}=d_\delta$.
The compact Casimir acts by
$\norm{\mu+\rho_c}^2-\norm{\rho_c}^2$ and the ambient one by
$\norm{\La}^2-\norm{\rho}^2$. Their difference gives
$\sum_\delta d_\delta g_\delta=B_\mu$, by skew adjointness on
$\p_0$. With $e_{-\alpha}$ the real conjugate of $e_\alpha$ and
$[e_\alpha,e_{-\alpha}]=H_\alpha$, we have
\[
 \norm{e_\alpha v}^2-\norm{e_{-\alpha}v}^2
      =(H_\alpha v,v)=(\mu,\alpha).
\]
Substitution gives \eqref{eq:col} with weights
$d_\delta g_\delta/B_\mu$. Opposite rows have opposite signs.
\end{proof}

\begin{lemma}\label{lem:proj}
Set $a_\alpha=(\mu+\rho_c,\alpha)$ and let $U_\alpha$ consist of
the $\xi\in\Phi$ for which $\xi-\alpha$ is a positive compact root.
Up to a common positive factor in each column one obtains
$p_{\alpha\delta}$ by starting with $p_{\delta\delta}=1$, setting
entries outside the downward cone of $\delta$ to zero and using
\begin{equation}\label{eq:rec}
 (a_\delta-a_\alpha)p_{\alpha\delta}
                  =\sum_{\xi\in U_\alpha}p_{\xi\delta}
\end{equation}
strictly below $\delta$.
\end{lemma}
\begin{proof}
The coupling operator, half the diagonal compact Casimir minus half
the sum of the two individual Casimirs, acts on the $\delta$-summand
by $a_\delta-(\rho_c,\beta)$. Pair its value on
$e_\alpha\otimes v$ with $Q_\delta(e_\alpha\otimes v)$.
The Cartan term contributes $(\mu,\alpha)p_{\alpha\delta}$.
For a positive compact root $\eta$ choose adjoint raising and lowering
operators $E,F$. Only $E\otimes F$ can contribute. If
$Ee_\alpha=e_\xi$ after choosing its phase, the minuscule string
gives $Fe_\xi=e_\alpha$. Now
\[
 e_\xi\otimes Fv
   =F_{\rm diag}(e_\xi\otimes v)-e_\alpha\otimes v .
\]
Since the projection commutes with the diagonal action, on moving
$F_{\rm diag}$ to the other side of the pairing we get
$p_{\xi\delta}-p_{\alpha\delta}$. By counting the possible changes
of two signs we have $|U_\alpha|=(\rho_c,\beta-\alpha)$.
This proves \eqref{eq:rec}.
A nonzero projection requires $\mu+\alpha$ to be a weight of
$E_{\mu+\delta}$, hence $\alpha\le\delta$. On the minuscule orbit
this is the order generated by downward root steps. Along every
such step $a$ strictly decreases. The recursion and the positive
partial trace imply $p_{\delta\delta}>0$. Normalize the reconstructed
column by its sum to obtain $p_{\alpha\delta}/d_\delta$.
\end{proof}

\begin{theorem}\label{thm:tree}
Let $E_{\mu_0}$ be a lowest type of a proposed unitary module and
$H=h(\mu_0)$. At each vertex $\mu$ of a finite rooted tree require
$B_\mu>0$. Form all columns with $\delta\in\mathcal D_\mu$ and
$h(\mu+\delta)\ge H$. Remove a column only if a child rooted at
$\mu+\delta$ certifies its absence. If at every vertex the remaining
list is empty or some integral row vector $y$ has strictly positive
pairing with every remaining column, the module cannot be unitary.
\end{theorem}
\begin{proof}
Suppose that the module is unitary. We prove by induction, starting
at the leaves, that the type at each vertex is absent. Otherwise,
by Proposition~\ref{prop:local}, zero is a convex combination of the
columns at this vertex. The columns below $H$ have coefficient zero
by minimality, and those removed at a child have coefficient zero
by induction. This is impossible if the remaining list is empty.
If it is nonempty, pairing with $y$ gives the same contradiction.
At the root we conclude that $E_{\mu_0}$ is absent, contrary to
our assumption.
\end{proof}

Note that we use the same $H$ throughout the argument, including
all types with $h(\mu)=H$. We do not apply the criterion when
$B_\mu=0$, as happens for the trivial representation. The existence
of a convex combination alone does not imply unitarity.

\newpage
\begin{example}[Equality of norms]
Consider the parameter
\[
 \begin{aligned}
 x&=91995, &\La&=\texttt{01101111},\\
 \lambda&=[-1,2,6,-4,2,1,1,1],&
 \nu&=[-1,1,9,-8,2,0,2,0].
 \end{aligned}
\]
Suppose the module is unitary. Its lowest type has
$2\mu=(28,8,8,8,8,8,8,-8)$ in the orthogonal coordinates above.
We have $H=1596$ and $B_\mu=980$.
Order the weights $\delta_i\in\Phi$ by decreasing lexicographic
order of $((\rho_c,\delta_i),\delta_i)$, starting at $i=0$.
Of the eight dominant neighbors, three lie below $H$. On the
remaining five columns of \eqref{eq:col}, the sum of rows
$0,18,30$ with coefficients $1,2,12$ has the following values,
by \eqref{eq:rec}.
\[
\begin{array}{c|rrrrr}
 i & 0 & 3 & 18 & 23 & 30\\ \hline
 &25681/4608&41/288&9641/96&-2113/6&7689/32
\end{array}
\]
Notice that $a_{\delta_{23}}=a_{\delta_{30}}=5$. Since $a$ decreases
strictly along a downward root step, these weights are incomparable.
Thus neither enters the recursion \eqref{eq:rec} for the other.

Put $t_i=d_{\delta_i}g_{\delta_i}$. Since $\sum t_i=980$ and
the weighted sum of the five entries is zero,
\[
 \frac{2113}{6}t_{23}\ge\frac{41}{288}(980-t_{23}),\qquad
             t_{23}\ge\frac{1148}{2899}>0.
\]
Thus unitarity would force $E_\kappa$ to occur, where
$\kappa=\mu+\delta_{23}$. For the spin summand $E_\sigma$ in
\eqref{eq:spin} specified below, we obtain the PRV constituent
$E_\gamma$ with
\[
 \begin{aligned}
  2\kappa&=(27,9,9,9,9,9,7,-7),&
  2\sigma&=(19,9,9,9,7,7,1,-1),\\
  2\gamma&=(8,6,6,2,2,0,0,0).
 \end{aligned}
\]
Now $\norm{\gamma+\rho_c}^2=\norm{\La}^2=312$. Thus $E_\gamma$
would contribute to Dirac cohomology. Yet in $E_8$ coordinates
$\gamma+\rho_c=[2,0,-1,2,1,0,1,0]$. Applying $s_2$ gives the
dominant weight $\texttt{10111010}\ne\La$. This contradicts
\cite[Theorem~2.3]{HP}. Hence the module is nonunitary.
\end{example}

\subsection{Exclusion of nonunitary representations}
\begin{computation}\label{comp:tail}
Of the $130{,}393$ parameters of full support, we exclude
$130{,}114$. The other $279$ agree with the full-support rows of
\texttt{unitary\_input4132.csv}.
\end{computation}
\begin{proof}[Verification]
We count each parameter at the first step at which we exclude it.
\[
\begin{array}{l|r}
 \text{certificate}&\text{parameters}\\\hline
 \text{strict inequality on a pencil}&69{,}387\\
 \text{opposite signs on lowest types}&31{,}329\\
 \text{separation at the initial type}&28{,}832\\
 \text{separation using further types}&397\\
\text{nonzero determinant in \eqref{eq:minor}}&169
\end{array}
\]

For each irreducible module we compute all its lowest $K$-types
in the \atlas\ convention. Counting separately for each parameter,
we obtain $265{,}088$ lowest $K$-types. We compared the complete
sets returned by \atlas\ with those obtained by the \texttt{lowest}
option of \texttt{restricted.py}. The comparison, including ties,
can be repeated with \texttt{check\_lowest.py} in \cite{E8Data}.

We set aside the trivial representation. No other finite-dimensional
irreducible representation can be unitary, since the Lie algebra is
simple and noncompact. For each lowest $K$-type $E_\mu$ we test
$\mu+n\beta$, $0\le n\le10$, against the $135$ spin summands.
By Lemma~\ref{lem:pencil}, one strict violation suffices. We draw
no conclusion from the absence of a violation for $n\le10$. After this test and
Lemma~\ref{lem:mixed}, we have $29{,}677$ parameters left, including
the trivial representation.

For each of the next two steps we add the $128$ half-spin weights
and retain the dominant neighbors. For each row in
\texttt{separators.jsonl.gz} we compute the columns by
\eqref{eq:rec}, divide each column by its sum, and evaluate the
functional in Theorem~\ref{thm:tree} over the rationals. We keep
every column at or above $H$ unless we have excluded the
corresponding type at a child. We thus exclude $28{,}832$
parameters at the initial type and $397$ more by passing to further
types. This leaves $448$ parameters. For $169$ of them the
determinant in \eqref{eq:minor} is nonzero, by the full-support
row of the table in Section~\ref{sec:signs}.

We record the regular lift and the decision for each parameter in
\texttt{full.csv.gz}. The separating inequalities can be checked
by \texttt{action.py} \cite{E8Data}. Comparing the remaining
$279$ parameters with the entries in Section~\ref{sec:finite},
we get agreement in every case.
\end{proof}

\subsection{Nonvanishing}
For $228$ of the $279$ unitary representations, we find a nonzero
coefficient of the Dirac index as a virtual compact character
\cite{AtlasSoftware,MPV}. We give one such highest weight and
its coefficient for each representation in \texttt{FS279.csv}.
The parameters in that file are numbered from $0$ to $278$.
One can compute these coefficients with the \texttt{index} option
of \texttt{native.py} \cite{E8Data}. For the remaining $51$
representations we use the action of $\p$ once more.

\begin{lemma}\label{lem:force85}
Let $X_0$ be infinite dimensional, irreducible and unitary,
of real infinitesimal character $\La$. Let $L$ be its set of lowest
$K$-types and let $H$ be their common value of $h$. Form the graph
of compact dominant weights with edges $\mu,\mu+\delta$,
$\delta\in\mathcal D_\mu$. Strike out a vertex $\tau$ in either
of the following circumstances.
\begin{enumerate}[label=\textup{(\roman*)}]
\item $h(\tau)<H$, or $h(\tau)=H$ and $\tau\notin L$.
\item For some $n\ge0$ and some spin summand,
\begin{equation}\label{eq:stop85}
 \norm{\dom_K(\tau+n\beta-\sigma_j)+\rho_c}^2
 \leq \norm{\La}^2 .
\end{equation}
\end{enumerate}
Delete the edges incident to the vertices struck out.
Allow the following further operations, in any order.
\begin{enumerate}[label=\textup{(\alph*)}]
\item At $\mu$ with $B_\mu>0$ take a row nonnegative on
every remaining column of \eqref{eq:col}. Delete, in both
directions, the edges with strictly positive pairing.
\item If the edge from $\mu$ to $\mu+\beta$ has been deleted,
strike out $\mu$ and delete all its incident edges.
\end{enumerate}
If finitely many operations strike out a member of $L$, then
$\HD(X_0)\ne0$.
\end{lemma}

\begin{proof}
Suppose $\HD(X_0)=0$. On every occurring compact type all the
Dirac inequalities obtained from PRV constituents are strict.
This holds on its whole pencil by Lemma~\ref{lem:pencil}.

Thus (i) and (ii) remove only absent types. For (a) pair the
convex relation with the indicated row. Every strictly positive
pairing forces the corresponding action component to vanish on
every copy of the source type. For an absent source the vanishing
is automatic. Skew adjointness for the real noncompact generators
gives the reverse vanishing.

For (b) we need the injectivity proved in
Lemma~\ref{lem:pencil}. A highest weight vector of $\p$ acts
injectively. On a highest weight vector of type $\mu$ its value
is a highest weight vector of type $\mu+\beta$. Hence vanishing
of this component of the action implies absence of $\mu$.
Induction gives the assertion.
\end{proof}

\begin{computation}\label{comp:nonzero}
All $51$ remaining full-support representations have nonzero
ordinary Dirac cohomology.
\end{computation}
\begin{proof}[Verification]
We use \texttt{lowest.csv.gz} and \texttt{action.py} in \cite{E8Data}.
For No.~266 we apply (ii) to the spherical type with $n=5$.
For the other $50$ parameters we follow the order given in
\texttt{force51.jsonl.gz}, using \eqref{eq:rec} for every remaining
neighbor. In (ii) we get $336$ strict inequalities and $419$
equalities. Before the last step we use $9{,}747$ rows in (a)
and apply (b) $354$ times. In each case we end by deleting a known
lowest type or its edge in the direction $\beta$. By
Lemma~\ref{lem:force85} this contradicts $\HD(X_0)=0$.
\end{proof}

\begin{example}[Nonzero Dirac cohomology without unitarity]
Take the irreducible module $X_0$ with
\[
 \begin{aligned}
 x&=27575,& \La&=\rho_c,\\
 \lambda&=[5,-1,-3,2,-1,4,-3,4],&
 \nu&=[4,-1,-3,1,-1,3,-3,3].
 \end{aligned}
\]
Its invariant form has signatures $(1,0)$ and $(0,1)$ on the
multiplicity spaces of the two types with highest weights
$[-5,1,5,-1,1,-1,4,-4]$ and $[-4,-1,4,1,-1,1,3,-3]$,
respectively. Nevertheless, of the $135$ types in \eqref{eq:spin}
exactly one occurs in $X_0$. It is $[1,0,5,0,0,4,0,1]_K$,
with multiplicity one, and belongs to $\mathbb S^-$.

All these compact types are self-dual. Hence the
$\fk$-fixed subspaces of $X_0\otimes\mathbb S^+$ and
$X_0\otimes\mathbb S^-$ have dimensions zero and one,
respectively. The Dirac operator is odd and commutes with $\fk$,
so it kills the invariant line. By complete reducibility for $\fk$,
only the trivial isotypic component can map to this line. The even
part of that component is zero, so the line has zero intersection
with the image of $D$. For any nonzero compact dominant $\gamma$,
the scalar in \eqref{eq:square} is
$\norm{\gamma}^2+2(\gamma,\rho_c)>0$. Thus no other type
can occur in the kernel, and
\[
       \HD^+(X_0)=0,\qquad \HD^-(X_0)=E_0 .
\]
In particular, the Dirac inequality on every type and even
nonzero Dirac cohomology together do not imply unitarity.
\end{example}

The computations for the two examples can be repeated with
\texttt{examples.at} and \texttt{examples.py} in \cite{E8Data}.
For the latter example we branch the irreducible character
through height $588$, the largest \atlas\ height of the $135$
targets. Both parameters were already counted in
Computation~\ref{comp:tail}.

\section{Representations with proper support}\label{sec:conclusion}
\subsection{A height bound for compact types}
At an interior point a single Dirac weight suffices to prove
nonvanishing. To decide which walls we may impose simultaneously,
we need all the Dirac weights at this point. We first give a
bound for the compact types that we have to compute.

Let $L$ be an equal-rank Levi subgroup and $K_L=K\cap L$.
We denote the two half sums by $\rho_L$ and $\rho_{c,L}$, and
the dominant infinitesimal character by $\xi$. We keep the
central character throughout.

\begin{lemma}\label{lem:height}
In an irreducible unitary module for $L$ every compact type
$E_\mu$ contributing to ordinary cohomology has \atlas\ height
at most $(2\rho_L,\xi)$. For each occurring $\mu$ in this range
and each highest weight $\sigma$ of a summand of the dual spin
module form $\eta=\dom_{K_L}(\mu-\sigma)$. The weights obtained
with $\eta+\rho_{c,L}\in W_L\xi$ are precisely the Dirac weights.
\end{lemma}
\begin{proof}
Suppose $E_\mu$ contributes to $E_\gamma$ through the spin
summand dual to $E_\sigma$. Then $E_\mu$ occurs in
$E_\sigma\otimes E_\gamma$. Projection of a highest weight
vector onto the highest line of the first factor tensored with
the second is nonzero. Indeed, if the least depth in the first
factor were positive, each raising operator in that factor
would kill the component of least depth, which is impossible.
Thus $\mu-\sigma$ is a weight of $E_\gamma$. Its dominant
conjugate $\eta$ is dominated by $\gamma$. If $\eta\ne\gamma$,
we would have
\[
 \norm{\eta+\rho_{c,L}}^2<\norm{\gamma+\rho_{c,L}}^2
                         =\norm{\xi}^2 .
\]
This violates Dirac's inequality for the PRV constituent of
$E_\mu\otimes E_\sigma^*$. The same PRV constituent and the
square formula give the converse.

For the height bound work on the derived algebra. With
$d=\dom_{W_L}(\mu+2\rho_{c,L})-\rho_L$ the height is
$(2\rho_L,q)$, where $q$ is the orthogonal projection of $d$
onto the dominant chamber \cite[\S2.1, (1)--(2)]{DDY}.
Using the highest line of $E_\gamma$ instead gives
$\mu=\gamma+\zeta$ for a weight $\zeta$ of the dual spin
module. Since $\gamma+\rho_{c,L}\in W_L\xi$ and
$\zeta+\rho_{c,L}$ is a signed half sum of the positive
roots of $L$, we have $d\le\xi$ in root order. Indeed
every Weyl conjugate of that half sum is below $\rho_L$.
Write $\xi-d=\sum t_i\alpha_i$ with $t_i\ge0$ and
$q=d+\sum s_i\alpha_i$ with $s_i\ge0$.
The projection has $q_i=0$ at all $i\in J=\{i\mid s_i>0\}$.
For the Cartan matrix $C$ of the derived algebra this gives
\[
 C_{JJ}(t-s)_J=\xi_J-C_{J,J^c}t_{J^c}\ge0.
\]
Here $\xi_J$ denotes the vector of simple labels on $J$.
The inverse of $C_{JJ}$ has nonnegative entries, so $s\le t$.
Pairing $\xi-q$ with $2\rho_L$ proves the bound.
\end{proof}

\subsection{Interior points and boundary values}

\begin{computation}\label{comp:proper85}
For the proper supports the final partition of the $71{,}693$
regions is
\[
\begin{array}{l|rr}
 &\text{nonzero ordinary cohomology}&\text{excluded}\\\hline
 \text{positive interior, character}&26{,}172&1{,}312\\
 \text{positive interior, other}&13{,}867&582\\
 \text{other interiors and their boundaries}&0&29{,}760\\\hline
 &40{,}039&31{,}654
\end{array}
\]
The two positive rows give $2{,}156$ and $3{,}853$ strings,
respectively.
\end{computation}
\begin{proof}[Verification]
For each proper support, including the empty support, we group
the parameters according to $x$ and $[t]$. We obtain $22{,}205$
interior parameters. We first consider the $16{,}196$ interiors
in the last row. Together with their $13{,}564$ boundary regions,
they account for $29{,}760$ cases.

For each exterior zero set $E$ put $T=S\cup E$ as before.
We calculate in $L_T$ at the character in \eqref{eq:levi}.
If $T=I$ the calculation takes place in $G$ itself. Otherwise
we use the good range equivalence of Proposition~\ref{prop:domain}.
We exclude $29{,}673$ parameters by \eqref{eq:minor}.
Their two keys are recorded in \texttt{windows.gz} with prefix
\texttt{P}. The parameters and signatures in
\texttt{signs\_proper85.csv.gz} of \cite{E8Data} are distributed
as follows.
\[
 \begin{array}{l|rr|r}
 & T\ne I & T=I &\text{total}\\ \hline
 E=\varnothing &16{,}135&0&16{,}135\\
 E\ne\varnothing &5{,}696&7{,}842&13{,}538\\ \hline
 &21{,}831&7{,}842&29{,}673
 \end{array}
\]
In particular, no exclusion on a boundary is inferred merely
from failure of unitarity at its interior.

In each of the remaining $87$ cases we take representatives of
the Weyl chambers of the Levi modulo its compact Weyl group.
For every representative, we find a compact root orthogonal to the
corresponding translate of the infinitesimal character. Thus no
translate is compact regular, and we can exclude all $87$ cases
by \cite{HP}. The central character does not enter these pairings.
All $87$ occur in proper Levis, $61$ at interiors and $26$ on
boundaries. We check that each chosen closed flag and the
parameter project to the same partial flag orbit. See
\texttt{empty87.csv} and \texttt{check\_fibers.py} in \cite{E8Data}.

We next consider the one-dimensional inducing modules. In the
flag fiber we take the dense orbit, $a_A=\rho$ and $[t]=0$.
Here we need the character of the full Cartan subgroup.
The orbit is detected by length
$|\Delta_S^+|-|\Delta_{c,S}^+|$, the dimension of the flag
variety minus the dimension of a closed orbit. The local system
is trivial, since $\lambda-\rho$ represents the zero character.
The intermediate extension from this dense orbit is the
untwisted structure sheaf and its sections give the trivial
module at this character. This identifies the $2{,}156$
character cases, for which the Dirac operator on the source
is zero. Its ordinary Dirac weights are obtained from the spin
module of the Levi.

For the other $3{,}853$ positive interiors we know unitarity
by Section~\ref{sec:finite}. Since the induction at the interior
is in the good range, the inducing modules are unitary.
For each such module we use ordinary \atlas\ branching
\cite{AtlasSoftware} through height
$(2\rho_S,a_A-r_S)=(2\rho_S,a_A)$, including the endpoint.
By Lemma~\ref{lem:height} with $\xi=a_A-r_S$ we obtain the set
of distinct Dirac weights. For this purpose we retain each
occurring compact type once, without computing Dirac
multiplicities. We find at least one Dirac weight for each of
the $3{,}853$ modules. We give the Levi parameters and compact
types in \texttt{levi.csv.gz}. For each of these modules we also
branched its Hermitian form through the same height. On each compact
type the sum of the two multiplicities agrees with the ordinary
multiplicity. For the branching and the calculation
of Dirac weights we use the \texttt{levi} option of
\texttt{native.py} and the program \texttt{levi.py}, respectively
\cite{E8Data}.

For each of the $6{,}009$ interiors we now apply \eqref{eq:indshift}.
We list the chamber representatives and the noncompact nodes outside
$S$ in \texttt{interiors.csv}. For a given $E$, we check whether
one of these sets of nodes contains the whole of $E$. Of the
$41{,}933$ regions over these interiors, we obtain $40{,}039$
with nonzero Dirac cohomology and $1{,}894$ with zero Dirac
cohomology by Proposition~\ref{thm:walls}. Among the $40{,}039$
regions, $1{,}209$ have $B=\varnothing$. Each is a single point
of its string and still has proper support. These points do not
add to the $279$ full-support representations.

As we have seen, none of the $13{,}564$ boundary regions over the
other $16{,}196$ interiors contributes to the Dirac series. With \texttt{strings.py} in \cite{E8Data} one can check
all the $71{,}693$ entries in \texttt{proper.csv.gz} and recover
the minimal forbidden sets for each string.
\end{proof}

\newpage
\subsection{Counting the strings}
In Table~\ref{tab:strings}, $s$ is the cardinality of the support
and $e$ is the number of exterior zeros. As in \cite[\S5]{DongCriterion},
we count each string once, in the column $e=0$. The other columns
give the numbers of boundary regions.
\begin{table}[htbp]\centering\small
\caption{Positive regions by $s=|S|$ and $e=|E|$}\label{tab:strings}
\begin{tabular}{@{}rrrrrrr@{}}
\toprule $s$& $e=0$ & $1$ & $2$ & $3$ & $4$ & Total\\\midrule
0 & 135 & 576 & 840 & 504 & 112 & 2,167\\
1 & 288 & 1,344 & 2,016 & 1,148 & 224 & 5,020\\
2 & 462 & 2,072 & 2,896 & 1,440 & 224 & 7,094\\
3 & 735 & 2,751 & 3,106 & 1,175 & 116 & 7,883\\
4 & 1,067 & 3,126 & 2,544 & 622 & 27 & 7,386\\
5 & 1,288 & 2,798 & 1,440 & 160 & 0 & 5,686\\
6 & 1,225 & 1,747 & 446 & 0 & 0 & 3,418\\
7 & 809 & 576 & 0 & 0 & 0 & 1,385\\
\midrule Total & 6,009 & 14,990 & 13,288 & 5,049 & 703 & 40,039\\
\bottomrule
\end{tabular}
\end{table}

The exterior subsets that fail the simultaneous wall test are
upward closed among admissible subsets. We list their minimal
elements in \texttt{walls914.csv}. There are $914$ such sets
on $778$ strings, with $216$, $651$, $46$ and $1$ of sizes $1$, $2$, $3$ and $4$
respectively. This gives the forbidden sets of the classification
theorem.

The interior points involve $5{,}963$ distinct KGB elements and
$6{,}006$ distinct pairs $(x,\nu)$. Table~\ref{tab:pairs} gives the
three pairs of strings which would be identified by the latter key.

To distinguish the three pairs, use the following congruence.
Write $\lambda^{(c)}$ for the interior vector in the
\texttt{lambda\_base} column of \texttt{series6288.csv}
\cite{E8Data} with component code $c$. The codes in each pair
are $0$ and $30$. If $l_J$ is the
row vector with ones in the displayed positions, then
$l_J(1-\thx)\equiv0$ and $l_J(\lambda^{(0)}-\lambda^{(30)})\equiv1$ modulo
two. This proves inequivalence, including after any common twist.

\begin{table}[htbp]\centering\small
\caption{Distinct strings with the same $x$ and $\nu$}\label{tab:pairs}
\begin{tabular}{@{}rclr@{}}
\toprule $x$ & $a_A$ & $\lambda^{(0)}-\lambda^{(30)}$ & $J$\\\midrule
23415 & \texttt{10010111} & $[2,-1,1,-1,1,-2,0,2]$ & $\{1,5\}$\\
28271 & \texttt{10010101} & $[2,-1,1,-1,1,-2,2,-2]$ & $\{1,5\}$\\
162187 & \texttt{10010111} & $[0,1,1,-1,-1,0,0,2]$ & $\{0,1\}$\\
\bottomrule
\end{tabular}
\end{table}

\begin{proof}[Proof of the classification theorem]
Let $X_0\in\Gd$. By Section~\ref{sec:weights} and
Proposition~\ref{prop:zero}, the zeros on the support are
prescribed. By Proposition~\ref{prop:domain} we may reduce to the
binary character $a_Z$. Lemma~\ref{lem:survive} gives its unique
surviving regular lift. Equation~\eqref{eq:fibre-cardinality} and
the enumeration in Section~\ref{sec:finite} account for all these
lifts and their finite characters.

For full support, by Computation~\ref{comp:tail} we have only
$279$ possibilities. All of them are unitary by \cite{AtlasDual}.
For $228$ of them the Dirac index is nonzero. For the other $51$
we have nonzero Dirac cohomology by Computation~\ref{comp:nonzero}.

For proper support, by Computation~\ref{comp:proper85} we obtain
$6{,}009$ strings with the stated boundary conditions. Conversely,
by Proposition~\ref{prop:domain} we may vary the positive exterior
coordinates in each of the $40{,}039$ regions without changing
unitarity or the nonvanishing of Dirac cohomology. By the same
proposition, two distinct entries cannot give equivalent modules,
since we have retained the finite character. This completes the
proof.
\end{proof}

\newcommand*{\GitHubURL}{https://github.com/luanyongzhi/Dirac_Series_E8_8}
\newcommand*{\RepositoryLink}{\space\mbox{\expandafter\url\expandafter{\GitHubURL}}}

\newpage
\section*{Acknowledgements}

We owe a special debt to Professor Chao-Ping Dong. In November 2023
he proposed that we study the Dirac series of $E_{8(8)}$. Later,
he entrusted the project to three of his students, the first,
second and fourth authors, and asked the third author to take
the lead. He cared a great deal about seeing the problem solved
and very little about taking credit for it.

In our early calculations for $E_{8(8)}$, \atlas\ would occasionally
crash even on large servers. When the third author consulted
Professor David Vogan in the summer of 2024, he suggested that we
try an experimental version of \atlas. We are deeply grateful to
Professor Vogan for his advice then and on many subsequent occasions.

In May 2026 Professor Vogan brought Professor Stephen D.~Miller's
work on $E_{8(8)}$ to our attention. In reply to a letter from the
third author, Professor Miller sent us his list of unitary
representations. We sincerely thank him for sharing these data,
which we use in Section~\ref{sec:finite}. After seven more months
of calculations and discussions we completed the classification.

We greatly appreciate the work of the Atlas group,
both in developing \atlas\ and in independently verifying the
unitarity of the representations on Miller's list.

\section*{Statements and declarations}

\subsection*{Funding}
L.~Ding is supported by the National Natural Science Foundation of
China (Grant No.~12501033) and the Guangdong Basic and Applied Basic
Research Foundation (Grant No.~2024A1515110043).
Y.~Luan is supported by the Shandong Provincial Natural Science
Foundation (Grant No.~ZR2025MS36).

\subsection*{Data availability}
The computational supplement \cite{E8Data} contains the programs,
classification tables, verification data and the $4{,}132$ entries
used from Miller's list. The file \texttt{README.md} explains how
to reproduce the calculations.
\par\noindent GitHub\RepositoryLink.

\subsection*{Competing interests}
The authors declare that they have no competing interests.

\subsection*{Declaration of generative AI use}
The authors used ChatGPT and Gemini to help
develop and refine the algorithm for finding candidates, check
mathematical arguments and references, simplify proofs and edit
the English. The authors reviewed and edited the resulting
material and take full responsibility for the manuscript.

\hypersetup{allcolors=black}

\end{document}